\documentclass[11pt,noindent]{amsart}
\usepackage{amssymb,amsmath,amsthm}
\usepackage{color}
\usepackage{graphicx}
\usepackage{epstopdf}
\usepackage{caption}
\usepackage{geometry}
\usepackage{hyperref}
\usepackage{mathrsfs}

\definecolor{gray}{rgb}{0.5,0.5,0.7}
\definecolor{white}{rgb}{1,1,1}
\definecolor{black}{rgb}{0,0,0}
\definecolor{dgreen}{rgb}{0,0.65,0}
\definecolor{pink}{rgb}{0.7,0.5,0.5}
\definecolor{redred}{rgb}{1,0,0.5}
\definecolor{red}{rgb}{1,0,0}
\definecolor{rose}{rgb}{1,0.5,0.5}
\definecolor{red1}{rgb}{.8,0,0}
\definecolor{myst}{rgb}{1,0.894,0.882}
\definecolor{azure}{rgb}{0.941,1,1}
\definecolor{magenta}{rgb}{1,0,1}
\definecolor{dblue}{rgb}{0,0,0.7}
\definecolor{dcyan}{rgb}{0,0.7,0.7}
\definecolor{dmagenta}{rgb}{0.8,0,0.8}
\definecolor{fymaroyalblue}{rgb}{0.06,0.25,0.41}

\definecolor{giallo}{rgb}{0.8,0.8,0}
\definecolor{verde}{rgb}{0,0.4,0.4}
\newcommand{\R}{{\mathbb R}}

\newcommand{\D}{{\mathcal D}}

\newcommand{\vertiii}[1]{{\left\vert\kern-0.25ex\left\vert\kern-0.25ex\left\vert #1
		\right\vert\kern-0.25ex\right\vert\kern-0.25ex\right\vert}}

\def\0  {\mathbb{O}}

\def\C  {\mathbb{C}}

\def\R  {\mathbb{R}}

\def\and {\quad \text{and} \quad}

\theoremstyle{definition}

\newtheorem*{problemP}{Problem $\boldsymbol{P}$}

\newtheorem*{problemQ}{Problem $\boldsymbol{Q}$}

\newtheorem*{P2'}{Problem $\boldsymbol{2'}$}

\newtheorem{theorem}{Theorem}[section]
\newtheorem{proposition}[theorem]{Proposition}

\newtheorem{definition}[theorem]{Definition}
\newtheorem{remark}[theorem]{Remark}

\numberwithin{equation}{section}
\numberwithin{theorem}{section}

\definecolor{giallo}{rgb}{1,0.7,0}
\definecolor{verdone}{rgb}{0,0.5,0.2}
\definecolor{arancione}{rgb}{1,0.35,0}

    \date{\today
}

\title[Identification of fractional exponent]{\bf Identification of the fractional exponent\\ in a class of abstract subdiffusion equations}

\begin{document}

	\maketitle

\centerline{\scshape Simone Creo}
{\footnotesize
	%% please put the address of the first author
	\centerline{Department of Theoretical and Applied Sciences, Universit\`a eCampus}
	%  % \centerline{Other lines}
	\centerline{Via Isimbardi 10, 22060 Novedrate (CO), Italy}
     \centerline{E-mail: simone.creo@uniecampus.it}
	%\centerline{ORCID IDs: 0000-0002-6384-8311}
	%https://orcid.org/0000-0002-2083-2344,https://orcid.org/0000-0002-6384-8311
}

\smallskip

\centerline{\scshape Maria Rosaria Lancia}
{\footnotesize
	%% please put the address of the first author
	\centerline{Department of Basic and Applied Sciences for Engineering, Sapienza Universit\`a di Roma}
	%  % \centerline{Other lines}
	\centerline{Via A. Scarpa 10, 00161 Roma, Italy}
     \centerline{E-mail: mariarosaria.lancia@uniroma1.it}
	%\centerline{ORCID IDs: 0000-0002-2083-2344, 0000-0002-6384-8311}
	%https://orcid.org/0000-0002-2083-2344,https://orcid.org/0000-0002-6384-8311
}

\smallskip

\centerline{\scshape Gianluca Mola\footnote{Corresponding author. Email: gianluca.mola@sorbonne.ae}}

{\footnotesize
	%% please put the address of the first author
	\centerline{SAFIR, Sorbonne University at Abu Dhabi}
	%  % \centerline{Other lines}
	\centerline{Al Reem Island, 38044 Abu Dhabi, UAE}
    \centerline{E-mail: gianluca.mola@sorbonne.ae}
	%\centerline{ORCID ID: 0000-0003-1585-372X}
	%https://orcid.org/0000-0003-1585-372X
}
\smallskip
\centerline{\scshape Silvia Romanelli}

{\footnotesize
	%% please put the address of the first author
	\centerline{Dipartimento di Matematica, Universit\`a  degli Studi di Bari Aldo Moro}
	%  % \centerline{Other lines}
	\centerline{Via E. Orabona 4, 70125 Bari, Italy}
    \centerline{E-mail: silvia.romanelli@uniba.it}
	%\centerline{ORCID ID: 0000-0001-5408-042X}
	%https://orcid.org/0000-0001-5408-042X
}

\smallskip
	
	\begin{abstract}
		Let $H$ be a real separable Hilbert space and $A:\D(A) \to H$ be a closed and self-adjoint positive operator. We study the inverse problem consisting in 
		the identification of the function $u: [0,T) \to H$ and the exponent $\alpha \in (0,1)$ fulfilling the fractional-in-time Cauchy problem
		\begin{equation*}  
			\begin{cases}
				\partial_t^{\alpha} u(t) + A u(t) = 0, \quad t \in (0,T),\\[2mm]
				u(0)= \phi \in H,
			\end{cases}
		\end{equation*}
		and the additional condition
		\begin{equation*}
			\|u(\overline{T})\| = \rho,
		\end{equation*}
		where $\|\cdot\|$ is the norm in $H$, $\phi \neq 0$ and  $\rho > 0$ are given, and $0<\overline{T}<T$ is a fixed measuring time-instant. Here, $\partial_t^{\alpha}$ denotes a Caputo-type fractional derivative.
		
		\smallskip
		
		Assuming that $\rho$ belongs to a suitable interval, we show that the problem of the identification of $\alpha$ and $u$ admits a unique solution, provided that $$
		e^{1-\gamma} \leq \overline{T} < T,
		$$ {where $\gamma$ denotes the Euler-Mascheroni constant, and this threshold is optimal.} Furthermore, we provide some concrete applications to real world problems.

	\end{abstract}

	%%%%%%%%%%%%%%%%%%%%%%%%%%%%%%%%%%%%%%

	\section{Introduction}\label{introduction}
	
	{Fractional partial differential equations play a fundamental role in modeling important phenomena in different fields such as physics, chemistry, engineering and, more recently, also in diagnostic medicine, see, e.g., \cite{Freeborn2015}, \cite{Hanyga2014}, \cite{Magin2008}, \cite{MetzlerKlafter2000}, \cite{Sui2015}, \cite{Zhou2010}, \cite{Zou2018}. }
	
	{In several concrete cases, the above phenomena are described by so-called subdiffusion partial differential equations, namely, evolution equations where the time-derivative has a fractional order belonging to $(0,1)$.}
	
	{The study of inverse problems concerning  the identification of the unknown parameters of a fractional partial differential equation has been widely investigated, see, e.g., \cite{CLMMR,CLMR,Durdiev,SerRuzTok}.\\    
		The problem of determining the order $\alpha$ of the fractional time-derivative in a subdiffusion {equation} is considered the most challenging, see, e.g., \cite[Conclusions and Open problems]{LLY}. Interesting contributions in determining the order of the  time-fractional derivative can be found also in \cite{AA}, \cite{AU}, \cite{HNWY}.}
	
	{Indeed, in this framework the main part of the results of the last decade focused on solving the uniqueness problem (cf. \cite{CNYY}, \cite{LY}, \cite{AY}}). 
	
	{Thus, it seems particularly relevant to obtain  both existence and uniqueness results for the above inverse problem, in the very general setting of fractional-in-time Cauchy problems, governed by a (possibly unbounded) positive self-adjoint operator acting on a  separable Hilbert space. 
		In the case of inhomogeneous subdiffusion initial boundary problems,  when the equation is  governed by an elliptic differential operator on a $N$-dimensional sufficiently regular domain,  valuable results were stated in \cite{AF}, \cite{AF2}. Indeed,  under suitable assumptions on the coefficients of the operator,  the source term and the initial datum, the  authors studied the inverse problems of determining the order of the Riemann-Liouville time-fractional derivative (resp. both the order of the Riemann-Liouville time-fractional derivative and the source function) by using the classical Fourier method and an {overdeterminating} condition expressed by a spatial integral of the solution at a fixed time instant (resp. two overdeterminating conditions expressed by a spatial integral of the solution at a fixed - not final -  time instant and a function describing only the spatial dependence of the solution at the final time instant).}
	
		In this paper, our aim is {to determine} %one of determining
        the order of the Caputo-type time-fractional derivative $\alpha\in (0,1)$ in {the} %a
        more general framework {of} %as the
        homogeneous subdiffusion initial value problems governed by a positive self-adjoint operator, acting on a  separable Hilbert space $H$ equipped with the norm $\Vert\cdot\Vert$ associated with its inner product. { More precisely, we intend to solve the problem of determining the fractional exponent $\alpha \in (0,1)$ and the function $u = u_{\alpha}: [0,T) \to H$ fulfilling the Cauchy problem
		$$
		\partial_t^{\alpha} u(t) + A u(t) = 0, \quad t \in (0,T), \quad 	u(0)=\phi
		$$
		for some given $\phi \in H$,
	under the additional condition consisting in the imposition of the value of the solution norm
	\begin{equation}\notag%\label{ac}
		\|u_\alpha(\overline{T})\| = \rho, {\quad \rho>0,} 
	\end{equation}
	 at a fixed measuring time-instant
	$0 < \overline{T} < T $.} Here, $\partial_t^{\alpha}$ denotes the fractional-in-time derivative of Caputo-type (see Subsection \ref{fractional}).
	
	{The main goal of this paper is to prove \emph{existence} and \emph{uniqueness} for the couple $(\alpha, u_\alpha(t))$, assuming that the data $\phi, \rho$ and $\overline{T}$ fulfill suitable limitations.}

{A first important tool we shall provide in order to achieve the task will be an explicit differentiation formula for the solution $u_{\alpha}(t)$ of the direct  problem with respect to $\alpha$ (cf. Subsection \ref{alphaderivative}) which, to the best of our knowledge, is new in {the} literature. This, together with the usual spectral decomposition of the solution, allows {us} to describe the derivative of $\|u_{\alpha}(t)\|$ using the celebrated Prabhakar functions, properly defined in Subsection \ref{functions}. Then, we will show how to control its sign by means of integral inequalities when $t$ is greater than the universal threshold $e^{1-\gamma}$, where $\gamma$ denotes the Euler-Mascheroni constant.
	The calculations of the limits of $\|u_{\alpha}(\overline{T})\|$ as $\alpha$ tends to $0^+$ and $1^-$ complete the study of existence and uniqueness for the fundamental inverse problems {concerning} fractional order models {of order $\alpha\in(0,1)$.
Finally, in Section~\ref{applications} we discuss concrete applications to
fractional diffusion Magnetic Resonance Imaging (MRI) and to anomalous
transport in porous media, where the exponent $\alpha$ encodes the
microstructure of the medium and our results show that it can be recovered
from a single scalar measurement.
	{
		\subsection*{Plan of the paper}      
        		{In Section~\ref{preliminaries} we collect some preliminaries on special functions, Chebyshev's
			inequality, Mittag-Leffler and Prabhakar functions. Moreover, we introduce  the key function
			$F_{\alpha,\lambda}$ (Subsection~\ref{auxiliary}), and recall basic definitions and results on operator semigroups and Caputo
			derivatives.} Section~\ref{ifp} is devoted to {rigorously state} %state rigorously
            the identification problem, and compute
		the derivative of the direct problem solution with respect to $\alpha$ (Subsection~\ref{elemantary}). {Then we prove} existence and uniqueness {results} through the
		monotonicity of $\alpha\mapsto\|u_{\alpha}(t)\|$ (Subsection~\ref{energy}). Section~\ref{another} shows how the techniques introduced in {the} previous sections can be applied to get the same results on another inverse problem {having a different additional condition.}
		Section~\ref{applications} discusses applications to fractional diffusion
		MRI and porous media.
	}
	
	\medskip

	\section{Preliminaries}\label{preliminaries}
	
	In this section, we describe some basic tools that will be needed in the course of our investigation, along with their properties that will be used in the sequel.

	\smallskip
	
	\subsection{Elementary functions} 
	For the reader's convenience, we recall definitions and basic properties of the {elementary} special functions $\Gamma(\cdot)$ (Euler gamma function), $\psi(\cdot)$ (digamma function), and $B(\cdot, \cdot)$ (beta function).
	Here
	$$
	{\Gamma(z):=\int_0^{\infty}e^{-t}t^{z-1}\, dt,  \quad Re\, \, z >0,}
	$$ 
	$$
	{\psi(z):=\frac{\Gamma '(z)}{\Gamma (z)}, \quad  Re\, z>0},
	$$
	$$
	{B(z,w) := \int_0^1 t^{z-1}(1-t)^{w-1}\, dt, \quad Re \, z>0, \quad Re \, w>0.}
	$$  
	
	{The following properties are well-known, see, e.g., \cite{Leb}.}
	
	\medskip
	
	\begin{itemize}
		
		\item[(1)] ${\psi(1)=\Gamma '(1)= -\gamma}$ {(Euler-Mascheroni constant)};
		
		\smallskip
		
		\item[(2)] ${\psi(n+1)= -\gamma +\displaystyle\sum_{k=1}^n \frac{1}{k}, \quad n=1,2,\dots}$;
		
		\smallskip
		
		\item[(3)] {$\psi$ is strictly increasing on $(0, +\infty)$}; 
		
		\smallskip
		
		\item[(4)] $B(z,w)
		= 
		\dfrac{\Gamma(z)\Gamma(w)}{\Gamma(z+w)}$.
		
	\end{itemize}

	\smallskip
	
	\subsection{Chebyshev's inequality} The following integral inequality (cf. \cite[Chapter 2]{HLP}) will play an important role in the sequel.
	\begin{theorem}[Chebyshev's inequality]\label{CI}
		Let $\left( X,\mu \right)$ be a measure space with $\mu(X) < \infty$, and consider two $\mu$-summable functions $f,g:X \to \R$ that fulfill the inequality
		$$
		\big(f(x) - f(y)\big) \big(g(x) - g(y)\big) \geq 0,% \quad (\text{resp.} \leq 0),
		$$
		for all $x,y \in X$. Then, there holds
		$$
		\int_X f\,g\,d\mu \geq \frac{1}{\mu(X)} \left(\int_X f\,d\mu\right) \left(\int_X g\,d\mu\right).
		$$
	\end{theorem}
	
	%\begin{proof}
	%We first see that inequality $(\ast)$ is equivalent to
	%$$
	%f(x)g(x) + f(y)g(y) \geq f(x)g(y) + f(y)g(x).
	%$$
	%Then, integrating on the product space $\big( X \times X,\mu \times \mu \big)$ and using Fubini's theorem, we get
	%\begin{align*}
	%& \iint_{X \times X}\big(f(x)g(x) + f(y)g(y) \big) d\mu(x) \times d\mu(y) = 2 %\left(\int_X d\mu(x)\right)  \left(\int_X f(x) g(x) d\mu(x)\right) \\[2mm]
	%\geq & \iint_{X \times X}\big(f(x)g(y) + f(y)g(x) \big) d\mu(x) \times d\mu(y) = 2 %\left(\int_X f(x)d\mu(x)\right) \left(\int_X g(x)d\mu(x)\right).
	%\end{align*}
	%Since $\mu(X) =\int_X d\mu(x)$, the claim is proven.
	%\end{proof}
	
	\smallskip
	
	\begin{remark}
		Notice that the first inequality in the statement is achieved if $X$ is an interval of $\R$ and the functions $f$ and $g$ are both increasing or decreasing therein. 
	\end{remark}
	
	\smallskip
	
	\subsection{Special functions}\label{functions} To represent the solutions of fractional order equations with suitable formulae,  {we need to introduce the relevant entire functions $\Phi_{\alpha} (\cdot)$, $E_{\alpha}(\cdot)$, $E_{\alpha,\beta}(\cdot)$, $E^{(k)}_{\alpha,\beta}(\cdot)$. {They are defined as follows for any $z\in\C$,}
		%The former is a special case of the Wright function %defined as 
		\begin{itemize}	
			\item[]
			$
			\Phi_\alpha(z) 
			=
			\displaystyle\sum_{n=0}^{\infty}\dfrac{(-z)^n}{n! \Gamma(1-(1+n)\alpha)}, \quad 0 < \alpha < 1 \quad (\text{\emph{Wright-Mainardi}}),
			$
			
			\item[] $E_{\alpha} (z)=\displaystyle\sum_{n=0}^{\infty}\frac{z^n}{\Gamma (\alpha n+1)},  \quad  \alpha\in\C, \quad Re \,  \alpha >0 \quad  
			(\text{\emph{Mittag-Leffler}}),$
			
			\item[] $E_{\alpha, \beta} (z)= \displaystyle\sum_{n=0}^{\infty}\frac{z^n}{\Gamma (\alpha n+\beta)}, \, \alpha,\beta\in\C, \quad  Re \,\alpha >0 \quad (\text{\emph{Two-parameters Mittag-Leffler}}),$

			\item[] $
			E_{\alpha, \beta}^{(k)}(z) 
			=
			\dfrac{1}{\Gamma(k)}\displaystyle\sum_{n=0}^{\infty}\dfrac{\Gamma(k + n) \, z^n}{n! \Gamma(\alpha n + \beta)}, \quad  \alpha, \beta, k \in \C, \quad Re \,\alpha >0 \,  \quad (\text{\emph{Prabhakar}}),
			$
		\end{itemize}
		
		where, {as before}, $\Gamma (\cdot)$ denotes the Euler gamma function. {Observe that}
		$$
		E^{(0)}_{\alpha,\beta}=\frac{1}{\Gamma (\beta)}, \quad 
		E^{(1)}_{\alpha,\beta}= E_{\alpha,\beta}, \quad \text{and}\quad 
		E_{\alpha, 1}^{(1)} = E_{\alpha}. 
		%\quad
		%\text{and}
		%\quad
		% E_{\alpha, \alpha}^{(1)} =E_{\alpha, \alpha}.
		$$
		
		\smallskip
		
		We now recall the main properties of the functions defined above that will be needed from now on (see, e.g., \cite{GCGGPPM}).
		
		\begin{proposition}\label{properties}
			Let $\alpha \in (0,1)$ and $t,\lambda  > 0$. Then:
			\begin{itemize}
				
				\item[\emph{(i)}] the Wright-Mainardi function $\Phi_{\alpha}$ is a probability density, that is
				$$
				\Phi_\alpha(t) \geq 0
				\quad
				\text{with}
				\quad
				\displaystyle \int_{0}^{\infty}\Phi_\alpha(t) \,dt= 1.
				$$

				\medskip
				
				\item[\emph{(ii)}] Under the further conditions $0 < \alpha k \leq \beta$, the restriction of the Prabhakar function on the negative real line $E_{\alpha, \beta}^{(k)}(-t)$ is positive and decreasing in $t$.
				
				\medskip
				
				\item[\emph{(iii)}] The following identities hold:
				\begin{enumerate}
					
					\smallskip
					
					\item $
					\displaystyle \int_{0}^{\infty} e^{-t\tau }\Phi_\alpha(\tau) \,d\tau
					= 
					E_{\alpha}(-t)$;
					
					\smallskip
					
					\item $\displaystyle \int_{0}^{\infty} \tau e^{-t\tau  }\Phi_\alpha(\tau) \,d\tau =  \dfrac{1}{\alpha} E_{\alpha, \alpha}(-t)$;
					
					\smallskip
					
					\item $\displaystyle \int_0^t(t-s)^{-1+\alpha}E_{\alpha,\alpha}(-\lambda(t-s)^\alpha)s^{-1+\alpha}E_{\alpha,\alpha}(-\lambda s^\alpha) \, ds
					=
					t^{-1+2\alpha}E_{\alpha, 2\alpha}^{(2)}(-\lambda t^{\alpha})$.
					
				\end{enumerate}

				%			\medskip
				%			
				%			\item[\emph{(iii)}] $\displaystyle \int_0^t\big(\ln s - \psi(1-\alpha)\big)(t-s)^{-1+2\alpha}E^{2}_{\alpha,2\alpha}(-c(t-s)^\alpha)ds
				%			=
				%			$.
			\end{itemize}
		\end{proposition}
		
		\begin{proof}
			Point \emph{(i)} is proven in \cite{GLM}, while \emph{(ii)}
			can be found in \cite[Theorem 2.1]{GHLP}. Identities (1), (2) and (3) in \emph{(iii)} are particular cases of more general formulae provided in \cite[Section 4]{GCGGPPM}.
		\end{proof}
		
		\smallskip
		
		\subsection{A key function}\label{auxiliary}
		We now define, for all $t > 0$, the following function
		\begin{align*}
			F_{\alpha, \lambda}(t)
			&	:=
			\dfrac{1}{\Gamma(1-\alpha)}
			\displaystyle \int_0^t\big(\ln s - \psi(1-\alpha)\big) \cdot E^{(2)}_{\alpha,2\alpha}(-\lambda(t-s)^\alpha) \cdot s^{-\alpha}(t-s)^{-1+2\alpha} \, ds,
			%		\\[2mm]
			%	&	=
			%	-\frac{\Gamma(1-\alpha)}{c}\frac{\partial}{\partial\alpha}E_\alpha(-ct^\alpha).
		\end{align*}
		where ${\psi(\cdot)}$ again denotes the digamma function.
		
		\smallskip
		
		The next result provides a \emph{sharp upper bound} for the zeros of $F_{\alpha, \lambda}(t)$, \emph{uniformly} in $\alpha$ and $\lambda$, and is a fundamental step for the sake of our final result.

		\begin{theorem}\label{fondamentale}
			Let $\alpha \in (0,1)$ and $\lambda  > 0$. Then, if $t \leq  e^{\psi(1-\alpha)}$, it holds that $
			F_{\alpha, \lambda}(t) < 0$, and, if $t \geq e^{1-\gamma}$, where $\gamma$ is the Euler-Mascheroni constant, it holds that $F_{\alpha, \lambda}(t) > 0$.
		\end{theorem}
		
		\begin{proof}
			Concerning the negativity interval of $F_{\alpha, \lambda}(t)$, it is immediately seen that, if $0 < s \leq t \leq e^{\psi(1-\alpha)}$, then the factor $\ln s - \psi(1-\alpha)$ in the integrating function is negative. As the other factors are positive, this implies $F_{\alpha, \lambda}(t) < 0$.

			On the other hand, the proof concerning the positivity interval requires more details, and we divide it in four steps. 
			
			\smallskip
			
			\noindent\emph{Step 1 (Integral inequality).} Since both functions 
			$$
			s \mapsto \ln s - \psi(1-\alpha)
			\quad
			\text{and}
			\quad
			s \mapsto E^{(2)}_{\alpha,2\alpha}(-\lambda(t-s)^\alpha)
			$$ 
			are monotone increasing on $(0,t)$ (cf. Proposition \ref{properties}-\emph{(ii)}), we can apply Chebyshev's inequality (cf. Theorem \ref{CI}) on the set $(0,t)$ endowed with the measure 
			$$
			f_{\alpha}(t,s)\, ds = s^{-\alpha}(t-s)^{-1+2\alpha} \, ds
			$$ 
			to get
			\begin{align}
				\label{ineq1.1}
				F_{\alpha, \lambda}(t)
				& \geq
				\dfrac{1}{\Gamma(1-\alpha)} \cdot \dfrac{1}{\displaystyle \int_{0}^{t}f_{\alpha}(t,s)\, ds} \cdot  I_{\alpha}(t) \cdot J_{\alpha, \lambda}(t),
			\end{align}
			where we set
			$$
			I_{\alpha}(t) = \int_0^t \big(\ln s - \psi(1-\alpha)\big) \cdot f_{\alpha}(t,s) \, ds
			\quad
			\text{and}
			\quad
			J_{\alpha, \lambda}(t) = \int_0^t E^{(2)}_{\alpha,2\alpha}(-\lambda(t-s)^\alpha)  \cdot f_{\alpha}(t,s) \, ds.
			$$
			Therefore, the sign of $F_{\alpha, \lambda}(t)$ depends solely on the integral $I_{\alpha}(t)$.
			
			\smallskip
			
			\noindent\emph{Step 2 (Rescaling the integral).} By means of the transformation $s = tu$, we deduce the identity
			\begin{align*}
				I_{\alpha}(t)
				= & 
				\,t^\alpha \, \int_0^1 \big(\ln (tu) - \psi(1-\alpha)\big) \cdot f_{\alpha}(1,u) \, du
				\\[2mm]
				= & 
				\, t^\alpha \, \left( \big(\ln t -  \psi(1-\alpha)\big) \int_0^1 f_{\alpha}(1,u) \, du + \int_0^1 \ln u  \cdot f_{\alpha}(1,u) \, du\right).
			\end{align*}
			
			\smallskip
			
			\noindent\emph{Step 3 (Explicit calculations).} Since 
			$$
			f_{\alpha}(1,u) = u^{-\alpha}(1-u)^{-1+2\alpha},
			$$ 
			we see that the direct formulae hold
			$$
			\displaystyle\int_0^1 f_{\alpha}(1,u) \, du 
			=
			B(1-\alpha,2\alpha)
			= 
			\dfrac{\Gamma(1-\alpha)\Gamma(2\alpha)}{\Gamma(1+\alpha)},
			%\quad
			%\text{and}
			%\quad
			%\displaystyle\int_0^1 \ln u \cdot f_{\alpha}(u) \, du = \dfrac{\Gamma(1-\alpha)\Gamma(2\alpha)}{\Gamma(1+\alpha)}\left(\psi(1-\alpha) - \psi(1+\alpha)\right)
			$$
			and
			$$
			\displaystyle\int_0^1 \ln u \cdot f_{\alpha}(1,u) \, du
			=
			\dfrac{\partial}{\partial z}{B(z,w)|_{(z,w)=(1-\alpha,2\alpha)}}
			=  \dfrac{\Gamma(1-\alpha)\Gamma(2\alpha)}{\Gamma(1+\alpha)}\big(\psi(1-\alpha) - \psi(1+\alpha)\big).
			$$
			Then, we finally have
			$$
			I_{\alpha}(t)
			=
			t^\alpha\dfrac{\Gamma(1-\alpha)\Gamma(2\alpha)}{\Gamma(1+\alpha)} 
			\left(\ln t -  \psi(1+\alpha)\right).
			$$
			
			\smallskip
			
			\noindent\emph{Step 4 (Conclusion).} Since $\psi$ is strictly increasing {on $(0,+\infty)$}, it turns out that the inequality \eqref{ineq1.1} is implied by
			$$
			\ln t \geq 1-\gamma = \psi(2) > \psi(1+\alpha),
			$$
			which holds for all $\alpha \in (0,1)$. The assertion is proven.
		\end{proof}
		
		\smallskip
		
		\begin{remark}\label{rem opt}
			Recalling that $E_{\alpha,\beta}^{(k)}(0) = 1/\Gamma(\beta)$, and relying on the explicit representation of the function $I_{\alpha}(t)$ provided in \emph{Step 3} of the previous proof, we are led to  
			\begin{align*}
				\lim_{\lambda \to 0^+} F_{\alpha, \lambda}(t) 	
				& =
				\dfrac{1}{\Gamma(1-\alpha) \Gamma(2\alpha)}
				\cdot 
				I_{\alpha}(t)
				=
				t^{\alpha}\dfrac{\ln t -  \psi(1+\alpha)}{\Gamma(1+\alpha)},
			\end{align*}
			for all $t>0$. If we set $t = e^{1-\gamma} = e^{\psi(2)}$, then
			\begin{align*}
				\lim_{\alpha \to 1^{-}}\left( \lim_{\lambda \to 0^+} F_{\alpha, \lambda}\left(e^{1-\gamma}\right)\right) 	
				& =
				\lim_{\alpha \to 1^{-}}
				e^{\alpha \psi(2)}\dfrac{\psi(2) -  \psi(1+\alpha)}{\Gamma(1+\alpha)} = 0.
			\end{align*}
			This implies that $e^{1-\gamma}$ is the \emph{optimal time} in order to have a positivity result for $F_{\alpha,\lambda}(t)$ \emph{uniformly} with respect to the parameters.
		\end{remark}

		\smallskip
		
		\subsection{Semigroups}\label{semigroup}
		{We denote by  $\R_+$ (respectively, $\overline{\R}_+$) the open interval $(0, +\infty)$ (respectively,  the closed interval $[0, + \infty)$).}
		Let $H$ be a real separable Hilbert space
		endowed with the scalar product $\langle\cdot,\cdot\rangle$
		and the related norm $\|\cdot\|$. Let also $A:\D(A) \to H$ be a closed and self-adjoint (possibly unbounded) operator. We shall also require $A$ to be strictly positive, i.e. $\langle Au,u\rangle \geq \lambda \|u\|^2$ for some $\lambda >0$ (\emph{coercivity constant}) and for all $u \in \D(A)$. 
		
		Under the further assumption that $\D(A)$ is compactly embedded in $H$, we recall that,  by means of the spectral decomposition theorem (see \cite{Tem} for details), there exist two sequences
		$$
		\displaystyle
		\{ \lambda_n\}_{n = 1}^{\infty} \subset (0,\infty) \text{ \emph{(eigenvalues)}}
		\quad \text{and} \quad \{ v_n\}_{n = 1}^{\infty} \subset \D(A) \text{ \emph{(eigenfunctions)}},
		$$
		such that
		$$
		Av_n = \lambda_n v_n, \quad n \geq 1,
		$$
		where $0 < \lambda = \lambda_1 < ... < \lambda_{n-1} < \lambda_n \uparrow \infty$ as $n \to \infty$ and
		the set of $v_n$ forms an orthonormal complete system in $H$, i.e.
		$$
		\displaystyle V_{\infty} =
		\bigcup_{n=1}^{\infty}\mathrm{span}\{v_1,\ldots,v_{n}\}
		$$
		is dense in $H$ and $\langle v_i,v_j\rangle = \delta_{i,j}$, and the spectral decomposition {holds}
		$$
		\phi = \sum_{n=1}^{\infty}\langle \phi,v_n\rangle v_n, \quad \phi \in H
		\quad
		\text{ and }
		\quad
		A\phi = \sum_{n=1}^{\infty}\lambda_n\langle \phi,v_n\rangle v_n, \quad \phi \in \D(A).
		$$

		Moreover, under the above assumptions,
		the operator $-A$ generates an analytic semigroup of
		contractions on $H$ denoted by
		$\{e^{- tA}\}_{t \ge 0}$ (cf. \cite[Chapter 7]{Brezis2}). 
		
		\smallskip
		
		Here we recall the main properties of the semigroup family we shall use in the following.
		\begin{proposition}\label{semigroup prop}
			Let $\{e^{- tA}\}_{t \ge 0}$ be the semigroup generated by $-A$ on $H$. Then:
			
			\smallskip
			
			\begin{itemize}
				\item[(1)] for all $\phi \in H$ the function $u(t) = e^{- tA}\phi$, $t \ge 0$, is the unique solution to the Cauchy problem
				\begin{equation*}%\label{}
					\begin{cases}
						u'(t) + Au(t) = 0, \quad t > 0,\\[2mm]
						u(0)=\phi,
					\end{cases}
				\end{equation*}
				with regularity
				$$
				u \in C(\overline{\R}_{+};H) \cap C^{1}(\R_{+};H) \cap C\left(\R_{+}; \D(A)\right);
				$$
				
				\smallskip
				
				\item[(2)] the identity 
				$$
				\dfrac{d}{dt}(e^{-t A}\phi) = -Ae^{- t A}\phi
				$$
				holds for all $t>0$ and all $\phi \in H$;
				
				\smallskip
				
				\item[(3)] the decay estimate
				$$
				\| e^{-t A} \|_{\mathcal{L}(H)} \leq e^{-\lambda t}
				$$
				holds for all $t\ge 0$, where $\| \cdot \|_{\mathcal{L}(H)}$ denotes the norm in the space $\mathcal{L}(H)$ of linear bounded functionals on $H$, and $\lambda > 0$ is the smallest eigenvalue of $A$;
				
				\smallskip
				
				\item[(4)] for all $t,s \in \overline{\R}_{+}$ it holds
				$$
				e^{-t A}e^{-s A} = e^{-(t+s) A} \quad (\text{\emph{semigroup identity}});
				$$
				
				\smallskip
				
				\item[(5)] for all $t \in \overline{\R}_{+}$ the operator $e^{-t A}$ is self-adjoint and injective in $H$;
				\smallskip
				
				\item[(6)] for all $\phi \in H$, the following spectral decomposition holds
				$$
				e^{-t A}\phi = \sum_{n=1}^{\infty} e^{-\lambda_n t}\langle \phi,v_n\rangle v_n,
				\quad t\ge 0.
				$$
			\end{itemize}
		\end{proposition}
		
		\smallskip
		
		\subsection{Caputo-type fractional derivatives}\label{fractional}
		
		Following the notations introduced in \cite{GW}, for all $\alpha \in (0,1)$ we set
		\begin{equation*}
			g_{\alpha}(t)
			=
			\begin{cases}
				\dfrac{t^{\alpha-1}}{\Gamma(\alpha)}, &  t >0,\\[3mm]
				0,  & t \leq 0.
			\end{cases}
		\end{equation*}
		Then, for any $T>0$ and for any 
		$$
		u \in C([0,T];H) \quad \text{with} \quad g_{1-\alpha}\ast u \in W^{1,1}(0,T;H),
		$$
		we define the Caputo-type fractional derivative of $u$ as
		$$
		\partial_t^{\alpha} u(t) 
		= 
		\dfrac{d}{dt}\left(g_{1-\alpha} \ast (u - u(0))\right)(t) 
		= 
		\dfrac{d}{dt} \int_{0}^{t}g_{1-\alpha}(s) \left(u(t-s) - u(0)\right)\,ds, \quad t\in (0,T).
		$$
		
		For ${\phi} \in H$ and $f: (0,T) \to H$ we introduce the (nonhomogeneous) linear fractional Cauchy problem
		\begin{equation}\label{fcp}
			\begin{cases}
				\partial_t^{\alpha} u(t) + Au(t) = f(t), & t \in (0,T),\\[3mm]
				u(0) = \phi.
			\end{cases}
		\end{equation}
		Next, we define a proper notion of solution for {the} problem above introduced (cf. \cite[Definition 2.1.4]{GW}).
		\begin{definition}
			We say that $u \in C\left([0,T);H\right)$ is a (strong) solution for \eqref{fcp} in the interval $[0,T]$ if $u(0) = \phi$ and for all $t \in [T_1,T_2] \subset (0,T)$ it holds {that}
			\begin{itemize}
				\item[\emph{i)}] $u(t) \in \D(A)$;
				\smallskip
				\item[\emph{ii)}] $\partial_t^{\alpha} u \in C\left([T_1,T_2];H\right)$;
				\smallskip
				\item[\emph{iii)}] the differential equation $\partial_t^{\alpha} u(t) + Au(t) = f(t)$ is fulfilled on $[T_1,T_2]$.
			\end{itemize}
		\end{definition}
		
		The following statement \cite[Theorem 2.1.7]{GW} concerns the well-posedness for \eqref{fcp}, and displays a useful representation formula for its solution.
		\begin{theorem}\label{formula}
			Let $f: (0,T) \to H$ fulfill the following assumptions
			\begin{itemize}
				\item[(a)] $f \in C^{0,\beta}\left((0,T);H\right)$ for some $\beta > 0$;
				\item[(b)] there exists $r  > 1/\alpha$ such that $\int_{0}^{T_0}\|f(t)\|^r\,dt < \infty$ for some $T_0>0$.
			\end{itemize}
			
			Then, there exists a unique solution of \eqref{fcp}, given by  
			$$
			u(t) 
			= 
			S_{\alpha}(t)\phi
			+
			\int_{0}^{t}P_{\alpha}(t-s)f(s)\,ds, \quad t \in (0,T),
			$$
			where we define the bounded operators $S_{\alpha}(t)$ and $P_{\alpha}(t)$ on $H$ as
			$$
			S_{\alpha}(t) \phi
			=
			\displaystyle \int_0^\infty\Phi_\alpha(\tau)e^{-\tau t^\alpha A}\phi\,d\tau
			\quad
			\text{and}
			\quad
			P_{\alpha}(t) \phi
			=
			\alpha t^{-1+\alpha}\displaystyle\int_0^\infty\tau\Phi_\alpha(\tau)e^{-\tau t^\alpha A}\phi\,d\tau,
			\quad 
			\phi \in H.
			$$
		\end{theorem}
	
	\smallskip
		
		\begin{remark}\label{stimeSP}
			As {$\displaystyle\int_{0}^{\infty}\Phi_\alpha(\tau)\,d\tau = 1$} (cf. Proposition \ref{properties}-\emph{(i)}), by means of Proposition \ref{semigroup prop}-(3), we deduce
			$$
			\|S_{\alpha}(t) \phi\| \leq \|\phi\|
			\quad
			\text{and}
			\quad
			\|P_{\alpha}(t) \phi\| \leq \alpha \dfrac{\Gamma(2)}{\Gamma(1+\alpha)}\|\phi\|t^{-1+\alpha},
			\quad
			t > 0,
			\quad \phi \in H.
			$$
			Moreover, directly from the definition, it is immediate to see that the $H$-valued functions
			$$
			\alpha \mapsto
			S_{\alpha}(t) \phi
			\quad
			\text{and}
			\quad
			\alpha \mapsto
			P_{\alpha}(t) \phi
			$$
			are continuous for all $t>0$ and all $\phi \in H$. Furthermore, by the spectral representation in Proposition \ref{semigroup prop}-(6), we get the identities
			\begin{align*}
				S_{\alpha}(t) \phi & 
				= 
				\sum_{n=1}^{\infty}\langle \phi,v_n\rangle 
				\left(\int_0^\infty e^{-\lambda_n\tau t^\alpha}\Phi_\alpha(\tau)\,d\tau \right) 
				v_n
				\\[2mm]
				& =
				\sum_{n=1}^{\infty} \langle \phi,v_n\rangle 
				\, E_{\alpha}(-\lambda_n t^\alpha) \,	
				v_n,
			\end{align*}
			and
			\begin{align*}
				P_{\alpha}(t) \phi & 
				= 
				\alpha t^{-1+\alpha}
				\sum_{n=1}^{\infty} \langle \phi,v_n\rangle 
				\left(\int_0^\infty \tau e^{-\lambda_n\tau t^\alpha}\Phi_\alpha(\tau)\,d\tau \right) 
				v_n
				\\[2mm]
				& =
				t^{-1+\alpha}
				\sum_{n=1}^{\infty} \langle \phi,v_n\rangle 
				\, E_{\alpha, \alpha}(-\lambda_n t^\alpha) \,	
				v_n,
			\end{align*}
			where we used the integral formulae provided by Proposition \ref{properties}-\emph{(iii)} (1) and (2), respectively, computed in the time-instants $\lambda_n t^{\alpha}$.
			
		\end{remark}
	
	\smallskip

		\section{The inverse fractional exponent problem}\label{ifp}
		
		In this section we state and prove the main abstract result in the paper, namely, the identification of the fractional exponent $\alpha$ in the homogeneous {version of} equation \eqref{fcp} (i.e., when $f(t) \equiv 0$), from the measurement of the energy of $u$ at a time-instant $\overline{T}$.
		
		On account to the functional setting introduced in Section \ref{preliminaries} and of the above notation, we can formulate the rigorous abstract formulation of the inverse problem we aim at investigating.
		\begin{problemP} 
			Find the fractional exponent $\alpha \in (0,1)$ and the function $u = u_{\alpha}: [0,T) \to H$ fulfilling the Cauchy problem
			\begin{equation}\label{eq}
				\begin{cases}
					\partial_t^{\alpha} u(t) + A u(t) = 0, \quad t \in (0,T),\\[2mm]
					u(0)=\phi,
				\end{cases}
			\end{equation}
			and the additional condition
			\begin{equation}\label{ac}
				\|u(\overline{T})\| = \rho,
			\end{equation}
			where $\phi \in H$ and  $\rho > 0$ are given, and $0 < \overline{T} < T $ is a fixed measuring time-instant.
		\end{problemP}
		
		From now on, we shall denote by 
		$$
		u_{\alpha}(t) = S_{\alpha}(t) \phi
		$$ 
		the solution of Cauchy problem \eqref{eq} at any instant $t > 0$ for all $\alpha \in (0,1)$. 
		
		\smallskip

		{
			Following the approach originally proposed in \cite{Mola} and \cite{MOPY} in order to reconstruct the diffusion constant in the limiting case $\alpha = 1$, we aim at proving both \emph{existence} and \emph{uniqueness} of the identification problem here under consideration.} To this end, the main questions we aim to answer are:
		\begin{align*}
			\textbf{\emph{(a)}} & \text{\emph{ for which measurement time $t$ is $\alpha \mapsto \|u_\alpha(t)\|$ monotone increasing/decreasing?}} \\[2mm]
			\textbf{\emph{(b)}} & \text{\emph{ what is the range of $\alpha \mapsto \|u_\alpha(t)\|$?}}
		\end{align*}
		{
			We stress that
			question \textbf{\emph{(a)}} is strictly related to the uniqueness of the solution to Problem $\boldsymbol{P}$ at a suitable time $\overline{T}$, while answering question \textbf{\emph{(b)}} would disclose the interval of compatible data $\rho$ such that existence can be achieved. 
		}
		
		\smallskip
		
		\subsection{Elementary properties of $u_{\alpha}$}\label{elemantary} The following results of regularity involving $u_\alpha$ and its time-derivative will be useful in the sequel.
		\begin{proposition}\label{u alpha prop}
			For all $T>0$ the following properties hold:
			\begin{itemize}
				\item[(1)] for all $\phi \in H$ there holds $u_{\alpha} \in C^{\infty}((0,T);H)$;
				
				\item[(2)] if $\phi \in \D(A)$ then $\dfrac{d}{dt}u_{\alpha}  \in L^{q}(0,T;H)$ for all $1\leq q<1/(1-\alpha)$, and the following identity holds
				$$
				\dfrac{d}{dt}u_{\alpha}(t) = - P_{\alpha}(t) A \phi.
				$$
				
				%\item[(3)]
			\end{itemize}
			
		\end{proposition} 
		
		\begin{proof}
			Point (1) follows directly from the definition of $S_\alpha(t)$ and Proposition \ref{semigroup prop}-(2). Concerning (2), since $- P_{\alpha}(\cdot) A \phi$ is formally the time-derivative of $S_{\alpha}(\cdot)\phi$, it suffices to show that it belongs to $L^q(0,T;H)$ for suitable values of $q$. This follows from the limitation displayed in Remark \ref{stimeSP}
			$$
			\|P_{\alpha}(t) A \phi\| \leq \alpha \dfrac{\Gamma(2)}{\Gamma(1+\alpha)}\|A\phi\|t^{-1+\alpha},
			$$
			and noticing that $t \mapsto t^{-1+\alpha}$ is $q$-summable on $(0,T)$ for all $1\leq q<1/(1-\alpha)$.
		\end{proof}
		
		\smallskip
		
		\subsection{Derivative with respect to $\alpha$}\label{alphaderivative}
		We now prove that the $H$-valued {mapping} $\alpha \mapsto u_{\alpha}(t)$ is {differentiable} for any $t>0,$ and  provide a representation formula for its derivative.
		
		Let $h>0$ be an increment small enough such that $\alpha+h \in (0,1)$. For all fixed $t>0$ it is immediate to realize that {the} difference
		$
		\left(u_{\alpha + h} - u_{\alpha}\right)(t)
		$
		fulfills the Cauchy problem
		\begin{equation}\label{eqdiff}
			\begin{cases}
				\partial_t^{\alpha} \left(u_{\alpha + h} - u_{\alpha}\right)(t)
				+
				A \left(u_{\alpha + h} - u_{\alpha}\right)(t)
				= 
				\left(\partial_t^{\alpha} - \partial_t^{\alpha+h}\right)u_{\alpha + h}(t), \quad t \in (0,T),\\[2mm]
				\left(u_{\alpha + h} - u_{\alpha}\right)(0)=0.
			\end{cases}
		\end{equation}
		
		{The} next proposition allows to apply Theorem \ref{formula} to {the} Cauchy problem \eqref{eqdiff}.
		
		\begin{proposition}\label{ipotesi}
			Let $\phi \in \D(A)$. Then, for all $T>0$ the subsequent properties are fulfilled:
			\begin{itemize}
				\item[(1)] the following identity holds
				$$
				\left(\partial_t^{\alpha} - \partial_t^{\alpha+h}\right)u_{\alpha + h}(t) 
				=\Big( g_{1-\alpha} - g_{1-\alpha-h}\Big)\ast\dfrac{d}{dt}u_{\alpha + h}(t),
				%=
				%\int_{0}^{t}\Big( g_{1-\alpha} - g_{1-\alpha-h}\Big)(s)\dfrac{d}{ds}u_{\alpha + h}(t-s)ds,
				\quad
				t \in (0,T);
				$$
				
				\item[(2)] $\left(\partial_t^{\alpha} - \partial_t^{\alpha+h}\right)u_{\alpha + h} \in  C^{\infty}((0,T);H)$;
				
				\item[(3)] there exists $r  > 1/(\alpha + h)$ such that $\left(\partial_t^{\alpha} - \partial_t^{\alpha+h}\right)u_{\alpha + h} \in L^r(0,T;H)$.
				
			\end{itemize}
			
		\end{proposition}
		
		\begin{proof} We prove separately the three points of the {assertion}.
			\begin{itemize}
				\item[(1)] The representation formula is an immediate consequence of the definition of fractional derivatives $\partial_t^{\alpha}$ and $\partial_t^{\alpha+h}$, and the regularity property for $\frac{d}{dt}u_{\alpha + h}$ displayed in Proposition \ref{u alpha prop}-(2). 
				
				\item[(2)] Using the identity in (1), the assertion follows from Proposition \ref{u alpha prop}-(1) and the general properties of the convolution product.
				
				\item[(3)] First, we notice that by a direct calculation we get
				$$
				g_{1-\alpha} - g_{1-\alpha-h} \in L^p(0,T) \quad \text{for} \quad 1 \leq p < 1/(\alpha + h) 
				$$
				and, by Proposition \ref{u alpha prop}-(2), there holds
				$$
				\dfrac{d}{dt}u_{\alpha + h} \in L^{p}(0,T;H) \quad \text{for} \quad 1\leq p<1/(1-\alpha-h).
				$$
				Next, consider the continuous function
				$$
				f(p,q) = \dfrac{1}{p} + \dfrac{1}{q} - 1
				\quad
				\text{on}
				\quad
				\left[1, 1/(\alpha + h) \right] \times \left[1, 1/(1-\alpha-h) \right].
				$$
				Since
				$$
				f(1/(\alpha + h), 1/(1-\alpha-h)) = 0
				< \alpha + h <
				f(1,1) = 1,
				$$
				by the intermediate property there exists a couple $(p,q)$ in the rectangle such that
				$$
				0 < f(p,q) <  \alpha + h.
				$$
				Therefore, if we set 
				$$
				\dfrac{1}{r} = f(p,q), 
				$$
				then $r > 1/(\alpha + h)$ and, by means of Young's inequality, from {the} identity in point (1) we get the upper limitation
				$$
				\,\,\,
				\quad
				\qquad 
				\left\|
				\left(\partial_t^{\alpha} - \partial_t^{\alpha+h}\right)u_{\alpha + h}
				\right\|_{L^{r}(0,T;H)}
				\leq 
				\left\|
				g_{1-\alpha} - g_{1-\alpha-h}
				\right\|_{L^{p}(0,T)}
				\left\|
				\dfrac{d}{dt}u_{\alpha + h}
				\right\|_{L^{q}(0,T;H)}
				< \infty.
				$$
			\end{itemize}
		\end{proof}
		
		Then, by means of Theorem \ref{formula} we see that 
		\begin{align*}
			\dfrac{1}{h}\left(u_{\alpha + h} - u_{\alpha}\right)(t) 
			& =
			\int_{0}^{t}P_{\alpha}(t-s)\left( \dfrac{g_{1-\alpha} - g_{1-\alpha-h}}{h}\right)\ast\dfrac{d}{ds}u_{\alpha + h}(s) \, ds\\[3mm]
			& = -
			\int_{0}^{t}\left( \dfrac{g_{1-\alpha} - g_{1-\alpha-h}}{h}\right)(s)\left[\int_{0}^{t-s}P_{\alpha}(t-s-r)P_{\alpha + h}(r)\phi \, dr\right]\,ds
			%, \quad t \in (0,T)
		\end{align*}
		where, in the last equality, we used the identity displayed by Proposition \ref{u alpha prop}-(2), along with the basic properties of the convolution product.
		Then a direct calculation yields
		\begin{align*}
			\lim_{h \to 0^+}\left(\dfrac{g_{1-\alpha} - g_{1-\alpha-h}}{h}\right)(s) & 
			= 
			\lim_{h \to 0^+}\dfrac{1}{h}\left[\dfrac{s^{-\alpha}}{\Gamma(1-\alpha)} - \dfrac{s^{-\alpha-h}}{\Gamma(1-\alpha-h)}\right]
			=
			\dfrac{\ln s - \psi(1-\alpha)}{\Gamma(1-\alpha)}s^{-\alpha},
			%		\\[3mm]
			%%		& 
			%%		= 
			%%		\dfrac{\Gamma(1-\alpha) \ln r - \Gamma'(1-\alpha)}{\Gamma(1-\alpha)^2}r^{-\alpha}
			%%		\\[3mm]
			%		& 
			%		= 
			%		\dfrac{\ln r - \psi(1-\alpha)}{\Gamma(1-\alpha)}r^{-\alpha},
		\end{align*}
		so that, by the dominate convergence theorem, we get
		\begin{align*}
			\dfrac{d^+}{d \alpha}u_{\alpha}(t)	& :=
			\lim_{h \to 0^+}\dfrac{1}{h}\left(u_{\alpha + h} - u_{\alpha}\right)(t) 
			=\\[3mm]
			&=
			-\dfrac{1}{\Gamma(1-\alpha)}
			\int_{0}^{t}\Big( \ln s - \psi(1-\alpha)\Big)s^{-\alpha}\left[\int_{0}^{t-s} P_{\alpha}(t-s-r) P_{\alpha}(r)A\phi \, dr\right]\,ds.
		\end{align*}
		
		Analogously, we can compute the left-derivative of $u_\alpha (t)$ with respect to $\alpha$ by computing the limit of the incremental ratio 
		$$
		\dfrac{d^-}{d \alpha}u_{\alpha}(t):= \lim_{h \to 0^+}\dfrac{1}{h}\left(u_{\alpha} - u_{\alpha-h}\right)(t),
		$$
		which yields the same value as above.
		
		\smallskip
		
		We recall the results proven in this subsection in the next {theorem}.
        
		\begin{theorem}\label{alpha-derivative}
			Let $\phi \in \D(A)$. Then, the function $\alpha \mapsto u_{\alpha}(t)$ is differentiable for all $\alpha \in (0,1)$ and  for all $t \in (0,T)$, and its derivative can be calculated as
			$$
			\dfrac{d}{d \alpha}u_{\alpha}(t)
			=
			-\dfrac{1}{\Gamma(1-\alpha)}
			\int_{0}^{t}\Big( \ln s - \psi(1-\alpha)\Big)s^{-\alpha}\left[\int_{0}^{t-s} P_{\alpha}(t-s-r) P_{\alpha}(r)A\phi \, dr\right]\,ds.
			$$
		\end{theorem}
		
		\smallskip
		
		\begin{remark}
			By means of the spectral decomposition identity for $P_{\alpha}(t)$ provided in Remark \ref{stimeSP} (applied to $A\phi$ and computed in the time-instants $\lambda_n(t-s-r)^{\alpha}$ and $\lambda_nr^{\alpha}$, respectively), we see that
			\begin{align*}
				\nonumber
				& 
				P_{\alpha}(t-s-r) P_{\alpha}(r)A\phi\\[2mm]
				\nonumber
				& =
				\sum_{n=1}^{\infty}\left\{ \lambda_n \langle \phi,v_n\rangle  (t-s-r)^{-1+\alpha} E_{\alpha, \alpha}(-\lambda_n (t-s-r)^\alpha) \, r^{-1+\alpha} E_{\alpha, \alpha}(-\lambda_n r^\alpha)\right\} v_n.
			\end{align*}
			Now,  Proposition \ref{properties}-\emph{(iii)} (3) (with $t$ replaced by $t-s$ and $s$ replaced by $r$) implies
			\begin{align*}
				\nonumber
				& 
				\int_{0}^{t-s} P_{\alpha}(t-s-r) P_{\alpha}(r)A\phi \, dr
				= 
				\sum_{n=1}^{\infty}\lambda_n \langle \phi,v_n\rangle (t-s)^{-1+2\alpha }E_{\alpha, 2\alpha}^{(2)}(-\lambda_n (t-s)^{\alpha}) \, v_n,
			\end{align*}
			so that, back to the differentiation identity provided by Theorem \ref{alpha-derivative}, we finally have
			\begin{align}
				\label{alpha-derivative-spectral}
				& 
				\dfrac{d}{d \alpha}u_{\alpha}(t)
				= 
				%		-\dfrac{1}{\Gamma(1-\alpha)} \sum_{n=1}^{\infty}\lambda_n \langle x,v_n\rangle 
				%		\int_{0}^{t}\Big( \ln s - \psi(1-\alpha)\Big)s^{-\alpha}(t-s)^{-1+2\alpha } E_{\alpha, 2\alpha}^{(2)}(-\lambda_n (t-s)^{\alpha}) \, ds \, v_n
				-\sum_{n=1}^{\infty}\lambda_n \langle \phi,v_n\rangle 
				F_{\alpha,\lambda_n}(t) \, v_n,
			\end{align}
			where the functions $F_{\alpha,\cdot}(t)$ have been defined in Subsection \ref{auxiliary}.
		\end{remark}

		\smallskip
		
		\subsection{The energy functional}\label{energy}
		We are now in  position to give a closed formula for the derivative with respect to $\alpha$ of the square norm of $u_{\alpha}(t)$. Back to the spectral decomposition identity for $u_\alpha(t) = S_{\alpha}(t){\phi}$ provided in Remark \ref{stimeSP} and the derivation formula \eqref{alpha-derivative-spectral}, we get
		\begin{align}
			\nonumber \dfrac{d}{d \alpha}\|u_{\alpha}(t)\|^2& =  
			%2\left\langle u_{\alpha}(t),\dfrac{d}{d \alpha}u_{\alpha}(t) \right\rangle =
			2\left\langle S_{\alpha}(t)\phi,\dfrac{d}{d \alpha}u_{\alpha}(t) \right\rangle\\[3mm]
			&= 
			\nonumber	
			-2
			\left\langle 
			\sum_{n=1}^{\infty}\langle \phi,v_n\rangle 
			\, E_{\alpha}(-\lambda_n t^\alpha) \,	
			v_n
			,
			\sum_{n=1}^{\infty}\lambda_n \langle \phi,v_n\rangle 
			F_{\alpha,\lambda_n}(t) \, v_n
			\right\rangle
			\\[3mm]
			&= 
			\nonumber	
			-2\sum_{n=1}^{\infty} \lambda_n \, |\langle \phi,v_n\rangle|^2 \,  E_{\alpha}(-\lambda_n t^\alpha) \, F_{\alpha,\lambda_n}(t).
		\end{align}
		
		\smallskip
		
		Recalling that $$
		\|e^{-tA}\phi\| < \|(A+\mathbb{I}_{H})^{-1}\phi\|
		$$
		for all $t \geq 1$ and all $\phi \neq 0$, where we have denoted by $\mathbb{I}_{H}$ the identity operator on $H$, and by $(A+\mathbb{I}_{H})^{-1}$ the inverse of the operator $A+\mathbb{I}_{H}$,
		we are in position to state our existence and uniqueness result.
		
		\begin{theorem}\label{existence-uniqueness}
			Let $e^{1-\gamma} \leq \overline{T} < T$. Then, for all $\phi \in \D(A)$, $\phi \neq 0$, and all 
			$\rho>0$ such that 
            $$
			\|e^{-\overline{T}A}\phi\| <  \rho < \|(A+\mathbb{I}_{H})^{-1}\phi\|,
			$$
			Problem $\boldsymbol{P}$ admits a unique solution $(\alpha,u_{\alpha}(t))$ defined on $[0,T)$.
		\end{theorem}
		
		\smallskip
		
		\begin{proof}
			Relying on the derivation formula obtained in the previous subsection, thanks to the positivity of functions $F_{\alpha,\cdot}(t)$ shown in Theorem \ref{fondamentale}, we can immediately deduce
			$$
			\alpha \mapsto \|u_\alpha(t)\| \text{ is \emph{monotone decreasing} on $(0,1)$}, 
			$$
			provided that $t \geq e^{1-\gamma}$.  Since 
			$$
			\lim_{\alpha \to 1^-}\|u_\alpha(t)\| = \|e^{-tA}\phi\|
			\quad
			\text{and}
			\quad
			\lim_{\alpha \to 0^+}\|u_\alpha(t)\| = \|(A+\mathbb{I}_{H})^{-1}\phi\|,
			$$
			the assertion is proven.
			
		\end{proof}
		
		\smallskip
		
		{
			\begin{remark}
				Another aspect concerning the study of {the} well-posedness for Problem $\boldsymbol{P}$, is also the continuous dependence of its solution $(\alpha,u_{\alpha}(t))$ on the data $(\phi,\rho)$. Indeed, it is possible to exploit a Lipschitz estimate with an explicit determination of the constant. However, this requires a few more details and will be the object of a forthcoming paper.
			\end{remark}
		}
		
		\medskip
		
		{
			\section{Identification of $\alpha$ under the determination of a Fourier coefficient}\label{another} 
			
			We now aim at showing that the arguments  proposed in Sections \ref{preliminaries} and \ref{ifp} to prove our well-posedness result are not limited to Problem $\boldsymbol{P}$. Indeed, the same conclusion holds if we consider the inverse problem consisting in the identification of $\alpha$ and $u_\alpha(t)$ in \eqref{eq} by imposing the measurement of a single Fourier coefficient of the solution. 
			
			\smallskip
			
			Relying on the notation introduced in Subsection \ref{semigroup}, the new inverse problem we aim at studying is the following.
			\begin{problemQ} 
				Find the fractional exponent $\alpha \in (0,1)$ and the function $u = u_{\alpha}: [0,T) \to H$ fulfilling the Cauchy problem
				\eqref{eq}
				and the additional condition
				\begin{equation}%\label{acf}
					\nonumber \left\langle u_\alpha(\overline{T}),v_N\right\rangle = \rho, 
                    \end{equation}
                where $N\geq 1$ is a fixed integer, $\phi \in H$ and  $\rho > 0$ are given, and $0 < \overline{T} < T $ is a fixed measuring time-instant.
			\end{problemQ}
			
			The problem has previously been studied in \cite{AF}, where existence and uniqueness in the recovery of $\alpha$ and $u_\alpha(t)$ have been proved in the case of an $n$-dimensional Cauchy problem featuring Riemann–Liouville fractional derivative, an elliptic operator $A$ endowed with periodic boundary conditions and a specific class of source terms, when the Fourier coefficient is the one corresponding to $N=1$.
			
			\smallskip
			
			In our case,
			back to representation formula \eqref{alpha-derivative-spectral} it is readily seen the identity
			$$
			\dfrac{d}{d \alpha}\left\langle u_\alpha(t),v_N\right\rangle
			= 
			%		-\dfrac{1}{\Gamma(1-\alpha)} \sum_{n=1}^{\infty}\lambda_n \langle x,v_n\rangle 
			%		\int_{0}^{t}\Big( \ln s - \psi(1-\alpha)\Big)s^{-\alpha}(t-s)^{-1+2\alpha } E_{\alpha, 2\alpha}^{(2)}(-\lambda_n (t-s)^{\alpha}) \, ds \, v_n
			-\lambda_N \langle \phi,v_N\rangle 
			F_{\alpha,\lambda_N}(t),
			$$
			so that, assuming further 
			$
			\left\langle \phi,v_N\right\rangle \neq 0,
			$ Theorem \ref{fondamentale} once again implies
			$$
			\alpha \mapsto \left\langle u_\alpha(t),v_N\right\rangle \text{ is }
			\begin{cases}
				\text{ \emph{monotone decreasing} on $(0,1)$ if $\left\langle \phi,v_N\right\rangle > 0$}, \\[3mm]
				\text{ \emph{monotone increasing} on $(0,1)$ if $\left\langle \phi,v_N\right\rangle < 0$},
			\end{cases}
			$$
			provided that $t \geq e^{1-\gamma}$. This, together with the limiting behavior 
			$$
			\lim_{\alpha \to 1^-}\left\langle u_\alpha(t),v_N\right\rangle = e^{-\lambda_Nt}\langle \phi,v_N\rangle 
			\quad
			\text{and}
			\quad
			\lim_{\alpha \to 0^+}\left\langle u_\alpha(t),v_N\right\rangle = \dfrac{\langle \phi,v_N\rangle}{1+\lambda_N},
			$$
			and the immediate inequality
			$$
			e^{-\lambda_Nt} < \dfrac{1}{1+\lambda_N}
			$$
			for all $t \geq 1$, leads us to the following well-posedness result.% subsumed in the next 
			\begin{theorem}\label{existence-uniqueness-Fourier}
				Let $e^{1-\gamma} \leq \overline{T} < T$. Then, for all $\phi \in \D(A)$, $\left\langle {{\phi},v_N}\right\rangle \neq 0$ and all $\rho > 0$ fulfilling the limitations
				$$
				e^{-\lambda_N \overline{T}}\langle \phi,v_N\rangle <  \rho < \dfrac{\langle \phi,v_N\rangle}{1+\lambda_N}
				\quad
				\text{if}
				\quad
				\left\langle \phi,v_N\right\rangle > 0,
				$$
				or
				$$
				-\dfrac{\langle \phi,v_N\rangle}{1+\lambda_N} <  \rho < -e^{-\lambda_N \overline{T}}\langle \phi,v_N\rangle
				\quad
				\text{if}
				\quad
				\left\langle \phi,v_N\right\rangle < 0,
				$$
				Problem $\boldsymbol{Q}$ admits a unique solution $(\alpha,u_{\alpha}(t))$ defined on $[0,T)$.
			\end{theorem}
			
			\smallskip
			
			\begin{remark}
				It is hereby worth {mentioning} a few words about the more general problem of the determination of $\alpha$ and $u_\alpha(t)$ in \eqref{eq} under measurement of a linear functional of the solution at a given time-instant $\overline{T}$, i.e.,
				$$
				\mathcal{F}(u_\alpha(\overline{T})) = \rho, \quad \mathcal{F} \in H^{\ast},
				$$
				where $H^{\ast}$ denotes the dual space of $H$. By means of the Riesz representation theorem, we know that
				$$
				\mathcal{F}(u_\alpha(\overline{T})) = \left\langle u_\alpha(\overline{T}),f\right\rangle
				$$
				for some $f \in H$, so formula \eqref{alpha-derivative-spectral} yields
				$$
				\dfrac{d}{d \alpha}\mathcal{F}(u_\alpha(t)) =
				\dfrac{d}{d \alpha}\left\langle u_\alpha(t),f\right\rangle
				= 
				-\dfrac{1}{\Gamma(1-\alpha)} \sum_{n=1}^{\infty}\lambda_n \langle \phi,v_n\rangle \langle f, v_n\rangle 
				F_{\alpha,\lambda_n}(t).
				$$
				However, the sign of the above sum is not easily determined, even if $t \geq e^{1-\gamma}$. This could be overtaken by a severe restriction on the sign of all products $\langle \phi,v_n\rangle \langle f,v_n\rangle $, which does not appear to have a direct physical interpretation.
			\end{remark}
	}}
	
	\medskip
	
	\section{Applications}\label{applications}
	The abstract theoretical framework developed in the preceding sections finds natural and compelling applications in real world problems. In particular, we consider non-invasive characterizations of biological tissue micro-structures via Fractional Diffusion Magnetic Resonance Imaging (fD-MRI) (see, e.g., \cite{Magin2008,Zhou2010,Hanyga2014}), and non-destructive characterizations of porous and heterogeneous materials, with primary applications in environmental hydrogeology \cite{Benson2000} and energy storage engineering \cite{Zou2018}.\\
	To frame these physical phenomena within our abstract theoretical setting, let $\Omega \subset \mathbb{R}^d$ ($d=2,3$) be a bounded domain with {boundary $\partial\Omega$ e.g. of class $C^{1,1}$}, which may represent a targeted biological Region of Interest (ROI), or a heterogeneous porous medium (e.g., a subsurface aquifer region, or an electrode-electrolyte volume in a lithium-ion cell). We choose the real separable Hilbert space $H = L^2(\Omega)$ endowed with the standard inner product and norm $\|\cdot\|_{L^2(\Omega)}$, and we consider the spatial diffusion operator $A : \mathcal{D}(A) \subset H \to H$ defined by
	\[
	Au = -\nabla \cdot (D(x)\nabla u),
	\]
	where the spatial diffusion tensor $D$ is {symmetric, with entries in $W^{1,\infty}(\Omega)$, and uniformly elliptic, i.e. $D(x)\xi\cdot\xi \ge d_0|\xi|^2$ for a.e.\ $x\in\Omega$, all $\xi\in\mathbb{R}^d$ and some $d_0>0$. Here $D(x)$ represents the apparent water diffusion tensor in fD-MRI \cite{Magin2008}, the effective dispersion tensor of the solute in subsurface hydrology \cite{Benson2000}, or the ionic diffusivity tensor in battery electrochemistry \cite{Zou2018}.}

	\smallskip

	\subsection{Biomedical imaging and fractional diffusion MRI}\label{subsec:MRI}
	In highly complex media, such as cerebral parenchyma or neoplastic masses, the microscopic transport of water molecules deviates significantly from the standard Gaussian diffusion governed by Fick's law ($\alpha = 1$). The presence of dense cellular packing, organelle membranes, and tortuous extracellular matrices induces anomalous subdiffusive trapping.

	We consider the operator $A$ defined above. When equipped, e.g., with homogeneous Dirichlet boundary conditions {(a modelling assumption, since $\partial\Omega$ is the artificial boundary of the ROI), $A$ is associated with a symmetric bilinear form which, by the uniform ellipticity of $D$ and the Poincar\'e inequality, is coercive on $H^1_0(\Omega)$; hence $A$ is densely defined, self-adjoint and strictly positive. Moreover, by elliptic regularity, $\mathcal{D}(A) = H^2(\Omega) \cap H^1_0(\Omega)$, and it} is compactly embedded in $L^2(\Omega)$ by the Rellich--Kondrachov theorem; therefore $A$ has compact resolvent and, consequently, a discrete spectrum of real positive eigenvalues $ \lambda_n$ and an orthonormal complete system of eigenfunctions $\{v_n\}_{n=1}^\infty$ in $H$. This establishes that the concrete partial differential operator which governs the spatial diffusion fits the abstract functional framework postulated in Section \ref{preliminaries}, ensuring that the evolution of the transverse magnetization $u(t,x)$ {(neglecting relaxation effects and the gradient-encoding term of the Bloch--Torrey equation)} is modeled} by the fractional Cauchy problem \eqref{eq}.

	Within this physiological context, the Caputo fractional order $\alpha \in (0,1)$ serves as an intrinsic quantitative biomarker of tissue heterogeneity and structural complexity. Lower values of the exponent characterize highly compartmentalized and disordered microenvironments, such as high-grade glioblastoma or dense tumor cores, while values approaching unity ($\alpha \to 1^-$) reflect homogeneous, healthy, or necrotic regions where structural transport barriers are diminished.
	% NOTE: the numerical range (alpha ~ 0.4-0.6) has been removed; it may be
	% reinserted only together with a specific clinical reference.
	The initial state $0\neq\phi \in \mathcal{D}(A)$} models the spatial profile of the radio-frequency excitation pulse applied at $t=0$, while the scalar overdeterminating condition $\|u(\overline{T})\|_{L^2(\Omega)} = \rho$ represents an idealized measurement of the signal energy at a fixed observation time-instant $\overline{T}$. 
%We stress that the signal actually acquired by pulse-gradient spin-echo (PGSE) sequences is related to the spatial integral of the magnetization, %$\big|\int_\Omega u(\overline{T},x)\,dx\big|$, rather than to its $L^2$-norm; the energy functional considered here should therefore be regarded %as a mathematically convenient proxy for the measured quantity.}

	{The existence and uniqueness of the solution of Problem $\boldsymbol{P}$, proved in Theorem~\ref{existence-uniqueness}, rely in particular on} the strict monotonicity of the forward-to-observation energy functional $\alpha \mapsto \|u_\alpha(\overline{T})\|_{L^2(\Omega)}$. As proved using the spectral decomposition in Section \ref{ifp}, the derivative of the square norm with respect to $\alpha$ is dictated by the positivity of the integral kernel $F_{\alpha,\lambda_n}(t)$, which embeds the Prabhakar generalized Mittag-Leffler functions and the digamma function $\psi(z)$. The {lower bound} $\overline{T} \ge e^{1-\gamma}$, where $\gamma \approx 0.577215$ denotes the Euler--Mascheroni constant, {provides} the temporal threshold.  {Consequently, for any observation instant $\overline{T} \ge e^{1-\gamma}$, the map $\alpha \mapsto \|u_\alpha(\overline{T})\|_{L^2(\Omega)}$ is strictly decreasing, so that a single global energy measurement $\rho$ uniquely identifies the anomalous exponent $\alpha$; moreover, the threshold $e^{1-\gamma}$ is asymptotically optimal as $\alpha \to 1^-$ (see Theorem~\ref{fondamentale} and Remark~\ref{rem opt}).}

	{Here $\overline{T}$ is a dimensionless time: if $t_0$ denotes the reference time used to nondimensionalize the model, the threshold corresponds to a physical observation time $T_{\mathrm{phys}}\ge e^{1-\gamma}\,t_0$.}\\
	From a clinical perspective, this result provides medical physicists and radiologists with a rigorous mathematical {criterion for choosing the observation time} in MRI pulse sequences, {supporting the unique identification of $\alpha$ from a single measurement, which may reduce the need for} invasive biopsies or continuous time-series data collection.

	\smallskip

	\subsection{Non-destructive {characterization of heterogeneous porous media}}\label{subsec:porous}
	In complex physical systems (such as contaminated aquifers with micro-fractured rock matrices or aging lithium-ion battery electrodes), mass and charge transport mechanisms deviate significantly from standard Fickian diffusion ($\alpha = 1$) \cite{MetzlerKlafter2000, Freeborn2015}. The presence of disordered pore networks, tortuous micro-channels, and dead-end pores induces anomalous subdiffusive behavior, where particle trapping times follow heavy-tailed distributions \cite{MetzlerKlafter2000}.

	If we consider the operator $A$ defined above, and prescribe, e.g., homogeneous Dirichlet boundary conditions on $\partial\Omega$, the same arguments as in Subsection~\ref{subsec:MRI} show that $A$ is self-adjoint and strictly positive, with compact resolvent and discrete spectrum. Consequently, the spatio-temporal evolution of solute concentration or lithium-ion density $u(t,x)$ is {modeled} by the abstract fractional Cauchy problem \eqref{eq}.

	In this physical context, the Caputo fractional exponent $\alpha \in (0,1)$ acts as a global structural {indicator, related to the tortuosity of the medium and  the distribution of trapping times induced by its pore and micro-fracture structure,} in the following way:
	\begin{itemize}
		\item smaller values of $\alpha \in (0,1)$ signify highly non-homogeneous structures with pronounced pore-trapping mechanisms, characteristic of clay-rich contaminated aquifers or severely aged battery electrodes suffering from Solid Electrolyte Interphase (SEI) layer growth and micro-cracking \cite{Benson2000, Zou2018};
		\item values of $\alpha$ approaching $1^-$ correspond to weakly heterogeneous {porous media with few trapping sites}.
	\end{itemize}
	The initial condition $0\neq\phi \in \mathcal{D}(A)$ represents an initial injection profile of a chemical tracer, or an initial electrical charge impulse, while the scalar overdeterminating condition $\|u(\overline{T})\|_{L^2(\Omega)} = \rho$ represents an idealized measurement of the energy of the system at a fixed time-instant $\overline{T}$. 
%Note that the physically accessible quantities, namely the total remaining tracer mass in hydrogeology or the residual stored charge, correspond %to the integral $\int_\Omega u(\overline{T},x)\,dx$, which differs from the $L^2$-norm; the latter is used here as an idealized global indicator %of the state of the system.}

	By Theorem~\ref{existence-uniqueness}, a single global scalar measurement $\rho$ taken at an observation time $\overline{T} \ge e^{1-\gamma}$ determines one and only one fractional exponent $\alpha$ (see also \cite{JinRundell2015} for a survey on inverse problems for anomalous diffusion). As before, the threshold $e^{1-\gamma}$ is asymptotically optimal as $\alpha\to1^-$.\\
	From an operational perspective, this theoretical result may help engineers and geophysicists to non-destructively assess the microstructural degradation and the degree of heterogeneity of complex materials without invasive sampling or continuous long-term monitoring \cite{Zou2018}.
    \bigskip

{\bf Acknowledgments.} The authors have been supported by the Gruppo Nazionale per l'Analisi Matematica, la Probabilit\`a e le loro Applicazioni (GNAMPA) of the Istituto Nazionale di Alta Matematica (INdAM). The work of S. C. and M. R. L. is based upon work from COST Action 24122 mSPACE, supported by COST (European Cooperation in Science and Technology), \href{www.cost.eu}{www.cost.eu}.
	
	%	\medskip
	%	
	%	\subsection{The Koch snowflake}\label{Koch}
	%	
	%	---
	%	
	%	\medskip
	%	
	%	\subsection{Application 1}\label{application 1}
	%	
	%	---
	%	
	%	\medskip
	%	
	%	\subsection{Application 2}\label{application 2}
	%	
	%	---
	%	
	%	\medskip
	%	
	%	\subsection{Application 3}\label{application 3}
	%	
	%	---
	
	\medskip
	
	%%%%%%%==References==%%%%%%%%%%%%%%%%%%%%%%%%%%%%

	%\textcolor{blue}{SILVIA:  Ashurov and Yamamoto arXiv 30 June 2026, Ashurov and Yamamoto arXiv 25 September 2026,      }

\end{document}